\documentclass[12pt,a4paper,reqno]{amsart}

\usepackage{amssymb}
\usepackage{amsmath}
\usepackage{mathrsfs}
\usepackage{times}
\usepackage{newcent}
\usepackage{xcolor}
\usepackage{graphicx}
\usepackage[hidelinks]{hyperref}
\usepackage[top=30truemm,bottom=30truemm,left=25truemm,right=25truemm]{geometry}
\usepackage{tikz}
\usepackage{comment}

\makeatletter
\@addtoreset{equation}{section}
\makeatother

\newtheorem{theorem}{Theorem}[section]
\newtheorem{lemma}[theorem]{Lemma}
\newtheorem{proposition}[theorem]{Proposition}
\newtheorem{corollary}[theorem]{Corollary}

\newcommand{\mc}[1]{{\mathcal #1}}

\newcommand{\mb}[1]{{\mathbf #1}}
\newcommand{\bb}[1]{{\mathbb #1}}

\newcommand{\ms}[1]{{\mathscr #1}}

\newcommand{\e}{\epsilon}

\newcommand{\lan}{\langle}
\newcommand{\ran}{\rangle}

\newcommand{\N}{\bb N}
\newcommand{\Z}{\bb Z}

\newcommand{\R}{\bb R}

\newcommand{\subheading}[1]{
  \par\medskip
  \noindent\textbf{#1}\par\nopagebreak\smallskip
}

\renewcommand{\P}[2][]{\bb P#1\!\left(#2\right)}
\newcommand{\E}[2][]{\bb E#1\!\left[#2\right]}

\begin{document}

\title[all tagged particles]{Fluctuations of all tagged particles in the one-dimensional symmetric simple exclusion process}
\author[K. Tsunoda]{Kenkichi Tsunoda}
\address{Faculty of Mathematics, Kyushu University, Japan.}
\email{tsunoda@math.kyushu-u.ac.jp}
\date{\today}

\begin{abstract}
We consider the one-dimensional symmetric simple exclusion process in equilibrium.
We prove that the suitably rescaled displacement field of all tagged particles
converges to a continuous centered Gaussian field, which can be expressed in
terms of the solution to the Edwards--Wilkinson equation with a two-sided
Brownian motion as its initial condition.
\end{abstract}

\maketitle

\section{Introduction}
\label{sec:ssep-explanation}

In this paper, we study the displacements of all tagged particles in the
one-dimensional nearest-neighbor symmetric simple exclusion process in
equilibrium. In dimensions two and higher, Kipnis and Varadhan
\cite{KipnisVaradhan1986} proved that the position of a tagged particle
converges under diffusive scaling to a Brownian motion. In one dimension,
particles cannot pass one another, which leads to a slower fluctuation
scale. Indeed, Arratia \cite{Arratia1983} proved a central limit theorem
for the displacement of a tagged particle at time $t$ on the scale
of $t^{1/4}$. De Masi and Ferrari \cite{DeMasiFerrari2002} gave another
proof by comparing the displacement with the current across a fixed bond.
Peligrad and Sethuraman \cite{PeligradSethuraman2008} proved that,
after rescaling, both processes converge to multiples of fractional
Brownian motion with Hurst parameter $1/4$.

The above results concern the motion of a single tagged particle.
We aim to establish, in an appropriate sense, the joint convergence
of the displacements of all particles. For this purpose, we introduce
the tagged-particle displacement field. In Theorem~\ref{thm:ssep-all-tagged},
we prove that this field converges in distribution to a continuous
centered Gaussian field with explicit covariance.

Our proof is motivated by the study of current fluctuations.
For the same process out of equilibrium, Jara and Landim
\cite{JaraLandim2006} obtained Gaussian limits for the finite-dimensional
distributions of the current and the position of a tagged particle.
Erhard, Franco and Xu \cite{ErhardFrancoXu2024} proved joint functional
limit theorems for currents and occupation times at finitely many
macroscopic points. In our case, the number of bonds we need to consider
grows with the spatial scale. We thus need a functional limit theorem
for the space-time current. Kumar \cite{Kumar2008} proved such a theorem
for independent random walks.

In our case, it is more convenient to work with the height
fluctuation field rather than the current field, since the position
of each tagged particle can be expressed in terms of the height
function. In Theorem~\ref{thm:ssep-height}, we prove that the height
fluctuation field converges to the solution of the Edwards--Wilkinson
equation on the whole line with a two-sided Brownian motion as its
initial condition. A related result for the height fluctuation field
on a finite interval was obtained by Etheridge and Labb\'e
\cite{EtheridgeLabbe2015}.

The dependence of the fluctuations on the particle label has also been
studied for the Atlas model. Dembo and Tsai \cite{DemboTsai2017} proved
that the centered particle positions, indexed by rank, converge to the
solution of an additive stochastic heat equation on the half-line with
Neumann boundary condition. Hern\'andez, Jara and Valentim
\cite{HernandezJaraValentim2017} obtained a similar limit for the
discrete Atlas model by considering a field which combines the current
and the initial fluctuations.

Dembo and Tsai also pointed out that for the Harris model one should
obtain the additive stochastic heat equation on the whole line
(see \cite[Remark~1.7]{DemboTsai2017}). We prove the analogous result
for the symmetric simple exclusion process at fixed density. Here we
measure the displacement of each particle from its own initial position.

The rest of this paper is organized as follows.
In Section~\ref{sec:ssep-main}, we introduce the model, define the
height fluctuation field and the tagged-particle displacement field,
and state our main results.
In Section~\ref{sec:ssep-proof-theorem-one}, we prove
Theorem~\ref{thm:ssep-height} by establishing tightness of the height
fluctuation fields and identifying the limit.
Finally, in Section~\ref{sec:ssep-uniform-tagged-inversion}, we use
the relation between the height function and the positions of the
tagged particles to deduce Theorem~\ref{thm:ssep-all-tagged}
from Theorem~\ref{thm:ssep-height}.

\section{Model and main results}\label{sec:ssep-main}

We consider the symmetric simple exclusion process on $\Z$.
Each particle attempts to jump to each of its two nearest neighbors at
rate $1/2$. An attempt succeeds only if the target site is vacant.
For background on exclusion processes, see Liggett \cite{Liggett1985}.
Let $L$ be the generator on $\{0,1\}^{\Z}$ given by
\begin{equation}\label{eq:ssep-main-generator}
 (Lf)(\eta):=\dfrac{1}{2}\sum_{x\in\Z}
       \{f(\eta^{x,x+1})-f(\eta)\},
\end{equation}
where $f:\{0,1\}^{\Z}\to\R$ is a local function and
$\eta^{x,x+1}\in\{0,1\}^{\Z}$ is defined by
\begin{align*}
\eta^{x,x+1}(y):=
\begin{cases}
\eta(x+1), & \text{if $y=x$,}\\
\eta(x), & \text{if $y=x+1$,}\\
\eta(y), & \text{otherwise.}
\end{cases}
\end{align*}
Fix $0<\rho<1$, and let $\nu_\rho$ be the product Bernoulli measure on $\{0,1\}^{\Z}$ with mean $\rho$.
Let $(\eta_{t})_{t\ge0}$ be the Markov process generated by $L$
starting from $\nu_{\rho}$.
We write $\bb P(\cdot)$ for the law of the process $(\eta_{t})_{t\ge0}$
and $\E{\cdot}$ for the corresponding expectation.

We use the standard graphical construction of the symmetric simple exclusion process.
On each unoriented bond $(x,x+1), x\in\Z$,
place an independent rate-$1/2$ Poisson clock $(\Pi_t(x))_{t\ge0}$.
Whenever this clock rings,
the occupation variables at $x$ and $x+1$ are exchanged.
Thus $(\eta(x), \eta(x+1))=(1,0)\to(0,1)$ is a jump to the right,
$(0,1)\to(1,0)$ is a jump to the left, and the configuration is unchanged for $(0,0)$ and $(1,1)$.
This graphical construction realizes the SSEP with generator~\eqref{eq:ssep-main-generator}.

Define the \emph{height} associated with $\eta_0$ by
\begin{equation*}
 h_0(x):=
 \begin{cases}
  \displaystyle\sum_{y=1}^{x}\{\eta_0(y)-\rho\},&\text{if $x>0,$}\\
  0,&\text{if $x=0,$}\\
  \displaystyle-\sum_{y=x+1}^{0}\{\eta_0(y)-\rho\},&\text{if $x<0.$}
 \end{cases}
\end{equation*}
Note that the height is already centered.
For each $x\in\Z$, evolve the height using the Poisson clocks $(\Pi_t(x))_{t\ge0}$ according to
\begin{equation*}
 h_t(x):=h_0(x)+\int_{(0,t]}
       \{\eta_{s-}(x+1)-\eta_{s-}(x)\}\,d\Pi_s(x),\quad t\ge0.
\end{equation*}
Hereafter, $\eta_{t-}(y):=\lim_{s\uparrow t}\eta_{s}(y)$ for each $y\in\Z$ and $t>0$.
That is, when the clock on the bond $(x,x+1)$ rings, only $h(x)$ changes, by the amount
$\eta_{s-}(x+1)-\eta_{s-}(x)$.
Since the clock on each fixed bond rings only finitely many times on bounded time intervals, the right-hand side is well defined.

For $N\in\N$, $t\ge0$, and $x\in\Z$, define the \emph{height fluctuation field} $H_{N}$ by
\begin{equation*}
 H_N(t,x/N):=\dfrac{1}{\sqrt N}h_{tN^2}(x),
\end{equation*}
and extend it linearly in the spatial variable on each interval $[x/N,(x+1)/N]$.
Then $H_N(t,\cdot)\in C(\R)$,
where $C(\R)$ stands for the set of continuous functions on $\R$.
We equip $C(\R)$ with the locally uniform convergence topology.
We then let $D([0,\infty),C(\R))$ be the Skorokhod space of $C(\R)$-valued c\`adl\`ag functions,
equipped with the usual Skorokhod $J_1$ topology and its Borel $\sigma$-field.
Note that, for each $N\in\N$, $H_N$ is a $D([0,\infty),C(\R))$-valued random variable.

For $t>0$ and $u\in\R$, set
\begin{equation*}
 p_t(u):=\dfrac{1}{\sqrt{2\pi t}}e^{-u^2/(2t)},\quad
 A_t(u):=\int_0^t p_s(u)\,ds.
\end{equation*}
Also set $A_0(u):=0$. For the heat semigroup, set $P_0:=I$ and, for $t>0$, define
\begin{equation*}
 (P_t\phi)(u):=\int_{\R}p_t(u-v)\phi(v)\,dv,
\end{equation*}
whenever the integral on the right-hand side is well defined.
Set $\chi:=\rho(1-\rho)$, and let $B$ be a two-sided Brownian motion on $\R$.
Thus $B$ is a Gaussian process on $\R$ with $B(0)=0$ and covariance
\begin{equation}\label{eq:ssep-main-B-covariance}
 \E{B(u)B(v)}
 =\dfrac{\chi}{2}\{|u|+|v|-|u-v|\}, \quad u,v\in\R.
\end{equation}

Let $W$ be standard space-time white noise independent of $B$, and for $t>0$ and $u\in\R$ define
\begin{equation}\label{eq:ssep-main-EW}
 \ms H(t,u):=(P_tB)(u)+\sqrt\chi
      \int_0^t\int_{\R}p_{t-s}(u-v)\,W(ds\,dv)
\end{equation}
and set $\ms H(0,u):=B(u)$.
As is well known, $\ms H$ is the mild solution of the Edwards--Wilkinson equation
\begin{equation}\label{eq:ssep-main-EW-equation}
 \partial_t\ms H=\dfrac{1}{2}\Delta \ms H+\sqrt\chi\,\xi,\quad \ms H(0,\cdot)=B
\end{equation}
and has a version that is continuous in space and time,
cf.~\cite[Theorems~2.1--2.2, p.~420]{Shiga1994}.
Here $\xi$ denotes space-time white noise.

We first state the scaling limit of the height fluctuation field.

\begin{theorem}\label{thm:ssep-height}
Under $\bb P$, the sequence of $D([0,\infty),C(\R))$-valued random variables $\{H_N\}_{N\in\N}$
converges weakly to $\ms H$ as $N\to\infty$.
\end{theorem}

Theorem~\ref{thm:ssep-height} is proved at the end of Section~\ref{sec:ssep-proof-theorem-one}.

We next state the result for tagged particles.
We consider the initial distribution
$\nu_\rho^\circ:=\nu_\rho\left(\,\cdot\mid\eta(0)=1\right)$
and denote the corresponding law by $\bb P^\circ$.
Set $X_0(0):=0$ and label the particles in increasing order of position as $\{X_k(t)\}_{k\in\Z}$ at time $t\ge0$.

For $N\in\N$, $t\ge0$, and $k\in\Z$, define the \emph{tagged-particle displacement field} $Y_{N}$ by
\begin{equation*}
 Y_N\!\left(t,\dfrac{k}{\rho N}\right):=\dfrac{X_k(tN^2)-X_k(0)}{\sqrt N},
\end{equation*}
and extend it linearly in the spatial variable on each interval $[k/(\rho N),(k+1)/(\rho N)]$.
Then $Y_N$ is a $D([0,\infty),C(\R))$-valued random variable.

Let $\ms Y$ be the continuous centered Gaussian field on $[0,\infty)\times\R$ with covariance
given, for all $s,t\ge0$ and $u,v\in\R$, by
\begin{equation}\label{eq:ssep-main-tagged-covariance}
 \E{\ms Y(t,u)\ms Y(s,v)}
 =\dfrac{1-\rho}{2\rho}
 \left\{
 A_t(u-v)
 +A_s(u-v)
 -A_{|t-s|}(u-v)
 \right\}.
\end{equation}

The following theorem is the main result of this paper.

\begin{theorem}\label{thm:ssep-all-tagged}
Under $\bb P^\circ$,
the sequence of $D([0,\infty),C(\R))$-valued random variables $\{Y_N\}_{N\in\N}$
converges weakly to $\ms Y$ as $N\to\infty$.
\end{theorem}

Theorem~\ref{thm:ssep-all-tagged} is proved at the end of
Section~\ref{sec:ssep-uniform-tagged-inversion}.

Theorem~\ref{thm:ssep-all-tagged} captures the scaling limit of
the fluctuations of ``all tagged particles.''
Informally, it asserts simultaneous convergence, for every $R,T>0$,
of the trajectories
\begin{equation*}
 \left(\dfrac{X_k(tN^2)-X_k(0)}{\sqrt N}\right)_{0\le t\le T},
 \quad k\in\Z,\quad |k|\le\rho RN,
\end{equation*}
of $2\lfloor\rho RN\rfloor+1$ particles,
through linear interpolation in the spatial variable $k/(\rho N)$.
The classical one-particle limit and joint convergence for any fixed
finite collection of particles follow as corollaries.

We first recover the classical limit for the particle initially at the origin.

\begin{corollary}[{\cite[Corollary~4.3]{PeligradSethuraman2008}}]\label{cor:ssep-fixed-labels}
Under $\bb P^\circ$, the sequence of $D([0,\infty),\R)$-valued random variables
\begin{equation*}
 \left\{\left(\dfrac{X_0(tN^2)-X_0(0)}{\sqrt N}\right)_{t\ge0}\right\}_{N\in\N}
\end{equation*}
converges weakly to $\left(\frac{1-\rho}{\rho}\sqrt{2/\pi}\right)^{1/2}B_{1/4}$ as $N\to\infty$,
where $B_{1/4}$ is standard fractional Brownian motion with Hurst parameter $1/4$.
\end{corollary}

Corollary~\ref{cor:ssep-fixed-labels} follows by applying the evaluation map at
$u=0$ to Theorem~\ref{thm:ssep-all-tagged} and using the covariance \eqref{eq:ssep-main-tagged-covariance} together with
$A_t(0)=\sqrt{2t/\pi}$.

We next consider two particles whose labels differ by order $N$.

\begin{corollary}\label{cor:ssep-two-tagged}
Fix $t>0$ and $\delta>0$.
Under $\bb P^\circ$, the sequence of $\R^2$-valued random variables
\begin{equation*}
 \left\{\left(
 \dfrac{X_0(tN^2)-X_0(0)}{\sqrt N},\,
 \dfrac{X_{\lfloor\delta N\rfloor}(tN^2)-X_{\lfloor\delta N\rfloor}(0)}{\sqrt N}
 \right)\right\}_{N\in\N}
\end{equation*}
converges weakly as $N\to\infty$ to a centered two-dimensional Gaussian distribution with covariance matrix
\begin{equation}\label{eq:ssep-two-tagged-covariance}
 \dfrac{1-\rho}{\rho}
 \begin{pmatrix}
  A_t(0) & A_t(\delta/\rho)\\
  A_t(\delta/\rho) & A_t(0)
 \end{pmatrix}.
\end{equation}
\end{corollary}

Corollary~\ref{cor:ssep-two-tagged} follows by evaluating the convergence of
Theorem~\ref{thm:ssep-all-tagged} at $u=0$ and $u=\lfloor\delta N\rfloor/(\rho N)$.
Since $\lfloor\delta N\rfloor/(\rho N)\to\delta/\rho$ and the limit field is continuous,
the limit is given by $(\ms Y(t,0),\ms Y(t,\delta/\rho))$.
The covariance matrix \eqref{eq:ssep-two-tagged-covariance} follows by substituting
$s=t$ and $u,v\in\{0,\delta/\rho\}$ into \eqref{eq:ssep-main-tagged-covariance}.

The correlation coefficient between the two components in the limit of
Corollary~\ref{cor:ssep-two-tagged} is $A_t(\delta/\rho)/A_t(0)$.
Note that, for fixed $t>0$,
\begin{equation*}
 \lim_{\delta\downarrow0}\dfrac{A_t(\delta/\rho)}{A_t(0)}=1,\quad
 \lim_{\delta\to\infty}\dfrac{A_t(\delta/\rho)}{A_t(0)}=0.
\end{equation*}
Thus the two limits become perfectly correlated as
$\delta\downarrow0$ and asymptotically independent as $\delta\to\infty$.

\section{Proof of Theorem~\ref{thm:ssep-height}}\label{sec:ssep-proof-theorem-one}

In this section, we work with the measure $\bb P$.
Throughout this section, constants are independent of $N$ and the space-time variables,
but may depend on the other parameters under consideration and may change from line to line.

\subheading{Tightness of $\{H_N\}_{N\in\N}$}

We first establish tightness of the height fluctuation fields.
We start by introducing the martingale decomposition of the height.
The following proposition is standard, and we omit its proof.

\begin{proposition}\label{prop:she-exact-mild}
For each $x\in\Z$, define the martingale $(M_t(x))_{t\ge0}$
with respect to the natural filtration of the graphical construction by
\begin{equation*}
 M_t(x):=\int_{(0,t]}
  \{\eta_{s-}(x+1)-\eta_{s-}(x)\}
  \{d\Pi_s(x)-\dfrac{1}{2}\,ds\},\quad t\ge0.
\end{equation*}
Then, for each $t\ge0, x\in\Z$, the height $h_t(x)$ has the martingale decomposition
\begin{equation}\label{eq:ips-discrete-she}
 h_t(x)=h_0(x)+\dfrac{1}{2}\int_0^t\Delta_1 h_s(x)\,ds+M_t(x),
\end{equation}
where $\Delta_1 f(x):=f(x+1)+f(x-1)-2f(x)$ for each $f:\Z\to\R$.
\end{proposition}

We next establish the spatial and temporal moment estimates for the height.

\begin{lemma}\label{lem:ssep-height-moments}
For every even integer $p\ge2$, the following estimates hold.
\begin{align}
 \E{\left|h_s(x)-h_s(y)\right|^p}^{1/p}&\le C_p|x-y|^{1/2},
       &&s\ge0,\ x,y\in\Z,
       \label{eq:ips-fixed-time-height-moments}\\
 \E{\left|h_{s+t}(x)-h_s(x)\right|^p}^{1/p}&\le C_pt^{1/4},
       &&s\ge0,\ t\ge1,\ x\in\Z.
       \label{eq:ips-height-time-moments}
\end{align}
\end{lemma}

\begin{proof}
We first prove \eqref{eq:ips-fixed-time-height-moments}. Fix $s\ge0$ and $x,y\in\Z$.
Consider the case $x<y$.
By the definition of $h_s$,
\begin{equation}\label{eq:ips-height-spatial-sum}
 h_s(y)-h_s(x)=\sum_{z=x+1}^{y}\{\eta_s(z)-\rho\}.
\end{equation}
Under $\bb P$, the variables $\{\eta_s(z)\}_{z\in\Z}$ are i.i.d. Bernoulli variables with mean $\rho$.
Therefore, \eqref{eq:ips-height-spatial-sum} and
the standard moment bound for sums of i.i.d. variables give
\begin{equation*}
 \E{|h_s(y)-h_s(x)|^p}
 =\E{\left|\sum_{z=x+1}^{y}\{\eta_s(z)-\rho\}\right|^p}
 \le C_p|y-x|^{p/2}.
\end{equation*}
The case $x=y$ is immediate, and the case $x>y$ follows by symmetry.

We next prove \eqref{eq:ips-height-time-moments}. Fix $s\ge0$, $t\ge1$, and $x\in\Z$.
By the graphical construction,
\begin{equation*}
 h_{s+t}(x)-h_s(x)\ \stackrel{\rm law}=\ h_t(x)-h_0(x).
\end{equation*}
It is therefore enough to prove
\begin{equation*}
 \E{\left|h_t(x)-h_0(x)\right|^p}^{1/p}\le C_pt^{1/4}.
\end{equation*}
For this purpose, for $\ell\in\N$ and $y\in\Z$, set
$w_\ell(y):=(\ell-|y|)_+/\ell^2$ and
$h_t^{(\ell)}(x):=\sum_{y=-\ell}^{\ell}w_\ell(y)h_t(x+y)$.
Then $h_t(x)-h_0(x)$ decomposes as
\begin{equation}
 \{h_t(x)-h_t^{(\ell)}(x)\}
 +\{h_t^{(\ell)}(x)-h_0^{(\ell)}(x)\}
 +\{h_0^{(\ell)}(x)-h_0(x)\}.
 \label{eq:ips-height-triangle-decomposition}
\end{equation}

We estimate the first and third terms in \eqref{eq:ips-height-triangle-decomposition}.
By Minkowski's inequality and the moment estimate \eqref{eq:ips-fixed-time-height-moments},
for every $r\ge0$,
\begin{equation*}
 \E{\left|h_r^{(\ell)}(x)-h_r(x)\right|^p}^{1/p}
 \le\sum_{y=-\ell}^{\ell}w_\ell(y)
                   \E{\left|h_r(x+y)-h_r(x)\right|^p}^{1/p}
 \le C_p\sqrt\ell.
\end{equation*}
For the second term in \eqref{eq:ips-height-triangle-decomposition},
observe that $w_\ell$ satisfies
\begin{equation*}
 \Delta_1 w_\ell(y)
 =\dfrac{1}{\ell^2}
 \left(\mb 1_{\{y=-\ell\}}-2\mb 1_{\{y=0\}}+\mb 1_{\{y=\ell\}}\right),
 \quad y\in\Z.
\end{equation*}
From this identity and \eqref{eq:ips-discrete-she}, we obtain
\begin{align*}
 h_t^{(\ell)}(x)-h_0^{(\ell)}(x)
 &=\dfrac{1}{2\ell^2}\int_0^t
      \{h_r(x-\ell)-2h_r(x)+h_r(x+\ell)\}\,dr+R_t^{(\ell)}(x),\\
 R_t^{(\ell)}(x)&:=\sum_{y=-\ell}^{\ell}w_\ell(y)M_t(x+y).
\end{align*}
By Minkowski's inequality and the moment estimate \eqref{eq:ips-fixed-time-height-moments}, we have
\begin{equation*}
 \E{\left|\dfrac{1}{2\ell^2}\int_0^t
       \{h_r(x-\ell)-2h_r(x)+h_r(x+\ell)\}\,dr\right|^p}^{1/p}
 \le \dfrac{C_pt}{\ell^{3/2}}.
\end{equation*}

Note that the quadratic variation of $R_\cdot^{(\ell)}(x)$ is given by
\begin{equation*}
 [R_\cdot^{(\ell)}(x)]_t
 =\sum_{0<s\le t}
   \{R_s^{(\ell)}(x)-R_{s-}^{(\ell)}(x)\}^2.
\end{equation*}
Since distinct Poisson clocks almost surely do not ring simultaneously, the quadratic variation
$[R_\cdot^{(\ell)}(x)]_t$ is bounded by
\begin{equation*}
 [R_\cdot^{(\ell)}(x)]_t
   \le\dfrac{1}{\ell^2}\sum_{y=-\ell+1}^{\ell-1}\Pi_t(x+y)
   =:\dfrac{1}{\ell^2}Z_{\ell,t}.
\end{equation*}
Here $Z_{\ell,t}$ has the Poisson distribution with parameter $(2\ell-1)t/2$.
For $t\ge1$, $\E{Z_{\ell,t}}\ge1/2$, so
the Burkholder--Davis--Gundy inequality \cite[Theorem~IV.48]{Protter2005}
and the standard Poisson moment formula give
\begin{equation*}
 \E{\left|R_t^{(\ell)}(x)\right|^p}^{1/p}
 \le C_p\E{[R_\cdot^{(\ell)}(x)]_t^{p/2}}^{1/p}
 \le \dfrac{C_p}{\ell}
          \E{Z_{\ell,t}^{p/2}}^{1/p}
 \le C_p\sqrt{t/\ell}.
\end{equation*}
Combining the above estimates with the decomposition \eqref{eq:ips-height-triangle-decomposition}, we obtain
\begin{equation*}
 \begin{aligned}
 \E{\left|h_t(x)-h_0(x)\right|^p}^{1/p}
\le C_p\left\{\sqrt\ell+\dfrac{t}{\ell^{3/2}}+\sqrt{t/\ell}\right\}.
 \end{aligned}
\end{equation*}
With $\ell=\lfloor\sqrt t\rfloor$, the right-hand side is bounded by
$C_p t^{1/4}$, completing the proof.
\end{proof}

We now turn to tightness of $\{H_N\}_{N\in\N}$,
using the moment estimates above.

\begin{lemma}\label{lem:ssep-field-tightness}
Under $\bb P$, the sequence $\{H_N\}_{N\in\N}$ is tight in $D([0,\infty),C(\R))$,
and every subsequential limit is supported on $C([0,\infty),C(\R))$.
\end{lemma}

\begin{proof}
For $N\in\N$, define
\begin{equation}
 F_N(n/N^2,x/N):=\dfrac{1}{\sqrt N}h_n(x),\quad x\in\Z,\ n\in\N_0
\label{F_N}
\end{equation}
and extend it linearly in each variable.
We first prove that $\{F_N\}_{N\in\N}$ is tight in $C([0,\infty),C(\R))$.
For this purpose, we show that for every even integer $p\ge2$,
\begin{equation}
 \E{\left|F_N(t,u)-F_N(s,v)\right|^p}^{1/p}
       \le C_p\{|u-v|^{1/2}+|t-s|^{1/4}\}
 \label{eq:ips-interpolated-height-increments}
\end{equation}
holds uniformly in $N\in\N$, $u,v\in\R$, and $s,t\ge0$.
Indeed, for $x,y\in\Z$ and $n,m\in\N_0$,
Lemma~\ref{lem:ssep-height-moments} gives
\begin{align*}
 \E{\left|\dfrac{1}{\sqrt N}\{h_n(x)-h_n(y)\}\right|^p}^{1/p}
       &\le C_p\left|\dfrac{x-y}{N}\right|^{1/2},\\
 \E{\left|\dfrac{1}{\sqrt N}\{h_n(x)-h_m(x)\}\right|^p}^{1/p}
       &\le C_p\left|\dfrac{n-m}{N^2}\right|^{1/4}.
\end{align*}
Since $F_N$ is obtained by scaling with spatial mesh $1/N$ and temporal mesh $1/N^2$
and interpolating linearly in each variable, we obtain
\begin{align*}
 \E{\left|F_N(t,u)-F_N(t,v)\right|^p}^{1/p}&\le C_p|u-v|^{1/2},\\
 \E{\left|F_N(t,v)-F_N(s,v)\right|^p}^{1/p}&\le C_p|t-s|^{1/4}.
\end{align*}
Adding these estimates yields \eqref{eq:ips-interpolated-height-increments}.
For any even integer $p>8$, \eqref{eq:ips-interpolated-height-increments}
and the Kolmogorov--Chentsov theorem imply that $\{F_N\}_{N\in\N}$ is tight in
$C([0,\infty),C(\R))$.

For a compact rectangle $K\subset[0,\infty)\times\R$
and a bounded function $f:K\to\R$, write
$\|f\|_K:=\sup_{z\in K}|f(z)|$.
Fix $T,R>0$ and set $K:=[0,T]\times[-R,R]$.
We next show that, as $N\to\infty$,
\begin{equation}\label{eq:ips-time-uniform-comparison}
 \|H_N-F_N\|_K\longrightarrow0
 \quad\text{in probability}.
\end{equation}
For this purpose, set
\begin{equation*}
 C_n(x):=\Pi_{n+1}(x)-\Pi_n(x),\quad x\in\Z,\ n\in\N_0.
\end{equation*}
For $r\in[n,n+1]$, we have
\begin{equation*}
 \begin{aligned}
 &\left|h_r(x)-\{(n+1-r)h_n(x)+(r-n)h_{n+1}(x)\}\right|\\
 &\quad\le(n+1-r)|h_r(x)-h_n(x)|
 +(r-n)|h_r(x)-h_{n+1}(x)|
 \le C_n(x).
 \end{aligned}
\end{equation*}
Since $F_N$ is defined as the linear interpolation
in space and time, 
for $x=\lfloor uN\rfloor$ and $n=\lfloor tN^2\rfloor$,
\begin{equation*}
 \left|H_N(t,u)-F_N(t,u)\right|
 \le\dfrac{1}{\sqrt N}\max_{y=x,x+1}C_n(y).
\end{equation*}
Therefore,
\begin{equation}\label{eq:ips-interpolation-error-bound}
 \|H_N-F_N\|_K
 \le\dfrac{1}{\sqrt N}\max C_n(x).
\end{equation}
Here the maximum is over
$x\in\Z$, $n\in\N_0$, $|x|\le\lfloor RN\rfloor+1$, and $0\le n\le\lfloor TN^2\rfloor$.
For all sufficiently large $N$, the number of such pairs $(x,n)$ is at most $3RTN^3$.
Since each $C_n(x)$ is a Poisson random variable with mean $1/2$,
the union bound and Markov's inequality give,
for every $\e>0$, as $N\to\infty$,
\begin{equation*}
 \P{\|H_N-F_N\|_K>\e}
 \le 3RTN^3\P{C_0(0)>\e\sqrt N}
 \le\dfrac{3RT\,\E{C_0(0)^8}}{\e^8N}
 \longrightarrow0.
\end{equation*}
Thus \eqref{eq:ips-time-uniform-comparison} holds in probability as $N\to\infty$.

The conclusion follows from the tightness of $F_N$ and \eqref{eq:ips-time-uniform-comparison}.
\end{proof}

\subheading{Characterization of subsequential limits}

We next aim to show that any subsequential limit is characterized as
a mild solution of the Edwards--Wilkinson equation \eqref{eq:ssep-main-EW-equation}.
For a locally integrable function $g:\R\to\R$ and $\phi\in C_c^\infty(\R)$, write
\begin{equation*}
 \lan g,\phi\ran:=\int_{\R}g(u)\phi(u)\,du.
\end{equation*}
For $\phi\in C_c^\infty(\R)$, define
\begin{align*}
 H_N^\phi(t)&:=\dfrac{1}{N^{3/2}}\sum_{x\in\Z}
                  \phi(x/N)h_{tN^2}(x),\\
 \Delta_N\phi(u)&:=N^2\{\phi(u+\dfrac{1}{N})+\phi(u-\dfrac{1}{N})-2\phi(u)\},\\
 \mc M_N^\phi(t)&:=H_N^\phi(t)-H_N^\phi(0)
                  -\dfrac{1}{2}\int_0^t H_N^{\Delta_N\phi}(s)\,ds.
\end{align*}

For any $\phi\in C_c^\infty(\R)$,
$(\mc M_N^\phi(t))_{t\ge0}$ is a martingale
and a standard calculation gives
\begin{align*}
 \mc M_N^\phi(t)
  =\dfrac{1}{N^{3/2}}\sum_{x\in\Z}\phi(x/N)M_{tN^2}(x).
\end{align*}
Moreover, for any $\phi,\psi\in C_c^\infty(\R)$,
the predictable quadratic covariation $\lan\mc M_N^\phi,\mc M_N^\psi\ran_t$ is given by
\begin{align*}
\lan\mc M_N^\phi,\mc M_N^\psi\ran_t
  &=\dfrac{1}{2N}\int_0^t\sum_{x\in\Z}
         \phi(x/N)\psi(x/N) \{\eta_{sN^2}(x)-\eta_{sN^2}(x+1)\}^2 \,ds.
\end{align*}
A standard calculation also shows that, for every $T>0$, as $N\to\infty$,
\begin{equation}\label{eq:ips-bracket-lln}
 \sup_{0\le t\le T}\left|\lan\mc M_N^\phi,\mc M_N^\psi\ran_t
 -\chi t\lan\phi,\psi\ran\right|\longrightarrow0
 \quad\text{in probability}.
\end{equation}

We can now identify every subsequential limit of $\{H_N\}_{N\in\N}$.

\begin{proposition}\label{prop:ips-limit-identification}
Suppose that a subsequence of the $D([0,\infty),C(\R))$-valued random variables
$\{H_N\}_{N\in\N}$ converges weakly to $\ms H_*$.
Then the law of $\ms H_*$ coincides with the law of $\ms H$ defined in \eqref{eq:ssep-main-EW}.
\end{proposition}

\begin{proof}
Recall the field $F_N$ defined in \eqref{F_N}.
By Lemma~\ref{lem:ssep-field-tightness} and \eqref{eq:ips-time-uniform-comparison}, 
the corresponding subsequence of the $C([0,\infty),C(\R))$-valued random variables
$\{F_N\}_{N\in\N}$ converges weakly to $\ms H_*$.
On the other hand, since the initial distribution is $\nu_\rho$,
the sequence of $C(\R)$-valued random variables $\{H_N(0,\cdot)\}_{N\in\N}$
converges weakly to a two-sided Brownian motion $B$ as $N\to\infty$.
Therefore
$\ms H_*(0,\cdot)$ has the same law as $B$. We henceforth write $B:=\ms H_*(0,\cdot)$.

For $f\in C(\R)$ and $\lambda>0$, set
$\|f\|_\lambda:=\sup_{u\in\R}e^{-\lambda|u|}|f(u)|$, and equip
\[
 C_{\rm tem}:=\{f\in C(\R):\|f\|_\lambda<\infty\text{ for every }\lambda>0\}
\]
with the topology induced by these norms.
We next claim that $\ms H_*$ is a continuous $C_{\rm tem}$-valued process.
Fix $T>0$ and an even integer $p>8$, and set $Q_{T,m}:=[0,T]\times[m,m+1]$.
Applying the Kolmogorov--Chentsov estimate to \eqref{eq:ips-interpolated-height-increments}
on $Q_{T,m}$, we obtain
\begin{equation}\label{eq:ips-FN-local-moment}
 \sup_{N\in\N}\E{\|F_N\|_{Q_{T,m}}^p}
       \le C_{p,T}(1+|m|^{p/2}),\quad m\in\Z,
\end{equation}
where $C_{p,T}$ is a constant independent of $m$.
Hence, by the Portmanteau theorem, for every $m\in\Z$,
\begin{equation*}
 \E{\|\ms H_*\|_{Q_{T,m}}^p}\le C_{p,T}(1+|m|^{p/2}).
\end{equation*}
A standard argument using Markov's inequality and the Borel--Cantelli lemma then shows that,
almost surely, for every $T<\infty$,
\begin{equation}\label{eq:ips-limit-growth}
 \sup_{\substack{u\in\R\\0\le t\le T}}
       \dfrac{|\ms H_*(t,u)|}{1+|u|}<\infty.
\end{equation}
Together with the continuity of $\ms H_*$ in $C(\R)$,
\eqref{eq:ips-limit-growth} implies that $\ms H_*$ is a continuous $C_{\rm tem}$-valued process.

Fix $\phi,\psi\in C_c^\infty(\R)$ and $T>0$.
Note that $\|\Delta_N\phi-\phi''\|_\infty=O(N^{-2})$.
By Lemma~\ref{lem:ssep-field-tightness},
we have the following limits in probability as $N\to\infty$:
\begin{align*}
 &\sup_{0\le t\le T}
 |H_N^\phi(t)-\lan H_N(t,\cdot),\phi\ran|\longrightarrow0,\\
 &\sup_{0\le t\le T}
 |H_N^{\Delta_N\phi}(t)-\lan H_N(t,\cdot),\phi''\ran|\longrightarrow0.
\end{align*}
Define
\begin{equation}
 \ms M_t^\phi:=\lan\ms H_*(t,\cdot),\phi\ran-\lan B,\phi\ran
                  -\dfrac{1}{2}\int_0^t\lan\ms H_*(s,\cdot),\phi''\ran\,ds.
 \label{eq:ips-limiting-martingale}
\end{equation}
Choose $R>0$ so that $\phi,\psi,\Delta_N\phi$ and $\Delta_N\psi$ are supported
in $[-R,R]$ for all $N$, and set $K=[0,T]\times[-R,R]$.
Recall the random variables $C_n(x)$ introduced in the proof of
Lemma~\ref{lem:ssep-field-tightness}.
By \eqref{eq:ips-interpolation-error-bound} and the fact that each $C_n(x)$
is a Poisson random variable with mean $1/2$, we obtain\begin{align*}
 \E{\|H_N-F_N\|_K^p}
 \le\dfrac{1}{N^{p/2}}
 \sum_{\substack{|x|\le\lfloor RN\rfloor+1\\
                  0\le n\le\lfloor TN^2\rfloor}}
 \E{C_n(x)^p}
 \le C_{p,K}N^{3-p/2}.
\end{align*}
Together with \eqref{eq:ips-FN-local-moment}, this yields
$\sup_{N\in\N}\E{\|H_N\|_K^p}<\infty$.
By definition, for $0\le t\le T$,
\begin{equation*}
 |\mc M_N^\phi(t)|+|\mc M_N^\psi(t)|
 \le C_{\phi,\psi,T}\|H_N\|_K
\end{equation*}
since the discrete Laplacians are uniformly bounded.
Thus, passing to the limit in the martingale identities using the preceding
convergence and \eqref{eq:ips-bracket-lln}, we obtain that
$(\ms M_t^\phi)_{t\ge0}$ is a continuous martingale with respect to
the natural filtration of $\ms H_*$, and
\begin{equation*}
 \lan\ms M^\phi,\ms M^\psi\ran_t=\chi t\lan\phi,\psi\ran.
\end{equation*}

By L\'evy's theorem \cite[Theorem~3.3.16, p.~157]{KaratzasShreve1991},
the family $\{\ms M^\phi:\phi\in C_c^\infty(\R)\}$
can be realized by a standard space-time white noise $W$, independent of $B$, such that
\begin{equation*}
 \ms M_t^\phi
 =\sqrt\chi\int_0^t\int_{\R}\phi(u)\,W(ds\,du).
\end{equation*}
Together with \eqref{eq:ips-limiting-martingale}, this shows that $\ms H_*$ is
a weak solution of \eqref{eq:ssep-main-EW-equation} with initial condition $B$ and noise $W$.
Conditioning on $B$ and applying \cite[Theorem~2.1]{Shiga1994},
we obtain the mild representation \eqref{eq:ssep-main-EW} for $\ms H_*$.
Hence $\ms H_*$ has the same law as $\ms H$. This completes the proof.
\end{proof}

We are in a position to prove Theorem~\ref{thm:ssep-height}.

\begin{proof}[Proof of Theorem~\ref{thm:ssep-height}]
By Lemma~\ref{lem:ssep-field-tightness}, $\{H_N\}_{N\in\N}$ is tight in
$D([0,\infty),C(\R))$. Hence every subsequence has a further subsequence
that converges weakly to a random field $\ms H_*$ in this space.
Proposition~\ref{prop:ips-limit-identification} implies that $\ms H_*$ and $\ms H$ have the same law.
Since every subsequential limit has the same law,
the sequence of $D([0,\infty),C(\R))$-valued random variables $\{H_N\}_{N\in\N}$
converges weakly to $\ms H$ as $N\to\infty$,
which completes the proof of Theorem~\ref{thm:ssep-height}.
\end{proof}

\section{Proof of Theorem~\ref{thm:ssep-all-tagged}}\label{sec:ssep-uniform-tagged-inversion}

Throughout this section we work with the Palm measure $\bb P^\circ$.

For each $t\ge0$ and $u\in\R$, define\footnote{The field $\widetilde H_N$ is precisely the rescaled particle current, usually denoted by $J_N$. We deliberately use the notation $\widetilde H_N$ to formulate our arguments entirely in terms of the height.}
\begin{equation}\label{eq:ips-height-difference-fields}
 \widetilde{H}_N(t,u):=H_N(0,u)-H_N(t,u),\quad
 \widetilde{\ms H}(t,u):=B(u)-\ms H(t,u).
\end{equation}
We first show that Theorem~\ref{thm:ssep-height}
also holds under the Palm measure $\bb P^\circ$.

\begin{lemma}\label{lem:ssep-Palm-height-coupling}
Theorem~\ref{thm:ssep-height} also holds under $\bb P^\circ$.
In particular, under $\bb P^\circ$, the sequence of
$D([0,\infty),C(\R))$-valued random variables
$\{\widetilde H_N\}_{N\in\N}$ converges weakly to
$\widetilde{\ms H}$ as $N\to\infty$.
\end{lemma}

\begin{proof}
We couple two SSEPs $(\eta_t)_{t\ge0}$ and
$(\eta^\circ_t)_{t\ge0}$ as follows.
Assume that the law of $\eta_0$ is given by $\nu_\rho$
and set $\eta_0^\circ(x):=\eta_0(x)$ for $x\ne0$ and
$\eta_0^\circ(0):=1$.
We evolve the two systems by the graphical construction with the same
Poisson clocks.

Let $h_t^\circ(x)$ be the height associated with $\eta_t^\circ$, and let
$H_N^\circ$ be the corresponding height fluctuation field, defined in the same
way as $H_N$.
Under the coupling, the two configurations either coincide or differ by one
discrepancy at every time. Hence, by the definitions of $H_N^\circ$ and $H_N$,
\begin{align*}
    \sup_{t\ge0,\,u\in\R}
    |H_N^\circ(t,u)-H_N(t,u)|
    \le \frac{1}{\sqrt N}.
\end{align*}
Since $H_N^\circ$ has the law of $H_N$ under $\bb P^\circ$,
Theorem~\ref{thm:ssep-height} implies the first assertion.
The second assertion follows from the continuous mapping theorem with the
map $f\mapsto f(0)-f$.
\end{proof}

The following lemma gives a deterministic relation between
the positions of tagged particles and the height.

\begin{lemma}\label{lem:ips-rank-inverse}
Let $\{x_k\}_{k\in\Z}\subset\Z$ be a strictly increasing sequence,
and for $x\in\Z$ set
\begin{equation*}
 r(x):=\max\{j\in\Z:x_j\le x\},\quad
 h(x):=r(x)-\rho x.
\end{equation*}
For every $m\in\N$, $A\ge0$, and $k\in\Z$, if
\begin{equation}\label{eq:ips-deterministic-inverse-estimate}
 \max_{\substack{x\in\Z\\|x|\le m}}|h(x)|\le A
 \quad\text{and}\quad
 |k|<\rho m-A,
\end{equation}
then
\begin{align*}
 |x_k|\le m
 \quad\text{and}\quad
 \left|x_k-\dfrac{k}{\rho}\right|\le\dfrac{A}{\rho}.
\end{align*}
\end{lemma}

\begin{proof}
Under the assumption \eqref{eq:ips-deterministic-inverse-estimate},
\begin{align*}
 &r(-m)=-\rho m+h(-m)\le-\rho m+A<k,\\
 &k<\rho m-A\le\rho m+h(m)=r(m).
\end{align*}
The first inequality gives $x_k>-m$, while the second gives
$x_k\le m$. Therefore $|x_k|\le m$, and
\eqref{eq:ips-deterministic-inverse-estimate} also gives
$|k-\rho x_k|=|h(x_k)|\le A$,
which completes the proof.
\end{proof}

For the SSEP, define $r_\tau(x):=\max\{k\in\Z:X_k(\tau)\le x\}$
for $\tau\ge0$ and $x\in\Z$.
Since $X_0(0)=0$, the definition of $h_0$ and
the graphical construction imply that, almost surely,
$r_\tau(x)=\rho x+h_\tau(x)$.

We now introduce some notation used in the following lemmas.
For $T,R>0$, write $K_{T,R}:=[0,T]\times[-R,R]$.
Fix $R,T>0$ and $L>R$. For each $N\in\N$, set $m_N:=\lfloor LN\rfloor$
and
\begin{equation*}
 A_N:=\|H_N\|_{K_{T,L}},\qquad
 \delta_N:=\frac{A_N}{\rho\sqrt N}+\frac{1}{\rho N},\qquad
 G_N:=\left\{\rho m_N- \sqrt{N}A_N > \rho RN + 1 \right\}.
\end{equation*}
By Lemma~\ref{lem:ssep-Palm-height-coupling} and the continuity of $\ms H$,
the sequence $\{A_N\}_{N\in\N}$ is tight under $\bb P^\circ$.
In particular, $A_N/\sqrt N\longrightarrow0$ in probability as $N\to\infty$.
It follows that $\delta_N\longrightarrow0$ in probability and, since
$m_N/N\to L>R$, $\P[^\circ]{G_N}\to1$ as $N\to\infty$.

We next estimate the deviations of the tagged particles
from their deterministic reference positions.

\begin{lemma}\label{lem:ips-tagged-localization}
On $G_N$, for every $(t,u)\in K_{T,R}$ and $k\in\{\lfloor\rho Nu\rfloor, \lfloor\rho Nu\rfloor+1\}$, we have
\begin{equation*}
 |X_k(tN^2)|\le m_N,\quad
 \left|\frac{X_k(tN^2)}{N}-u\right|\le\delta_N.
\end{equation*}
\end{lemma}

\begin{proof}
Fix $(t,u)\in K_{T,R}$ and let $k\in\{\lfloor\rho Nu\rfloor, \lfloor\rho Nu\rfloor+1\}$.
For $|x|\le m_N$, 
it follows from the definition of $A_{N}$ that $|h_{tN^2}(x)|\le\sqrt N A_N$.
On $G_N$, we have $|k|\le\rho RN+1<\rho m_N-\sqrt N A_N$.
Thus Lemma~\ref{lem:ips-rank-inverse} with $m=m_N$ and $A=\sqrt N A_N$ gives
\begin{equation}\label{eq:ips-uniform-inverse-application}
 |X_k(tN^2)|\le m_N,\quad \text{and} \quad
 \dfrac{|X_k(tN^2)-k/\rho|}{\sqrt N}\le\dfrac{A_N}{\rho}.
\end{equation}
Since $|k-\rho Nu|\le1$, \eqref{eq:ips-uniform-inverse-application} gives
\begin{equation*}
 \left|\dfrac{X_k(tN^2)}{N}-u\right|\le\delta_N,
\end{equation*}
which completes the proof.
\end{proof}

The next lemma establishes a connection between the tagged-particle
displacement field and the height fluctuation field.

\begin{lemma}\label{lem:ips-tagged-height-comparison}
Under $\bb P^\circ$, as $N\to\infty$,
\begin{equation*}
 \rho Y_N-\widetilde{H}_N\longrightarrow0
 \quad\text{in probability in } D([0,\infty), C(\R)).
\end{equation*}
\end{lemma}

\begin{proof}
Fix $R,T>0$ and $L>R$. Recall that $K_{T,R}=[0,T]\times[-R,R]$
and let $m_N,A_N,\delta_N$ and $G_N$ be
as defined above Lemma~\ref{lem:ips-tagged-localization}.
To prove the lemma, it suffices to show that
\begin{equation*}
 \|\rho Y_N-\widetilde H_N\|_{K_{T,R}}\longrightarrow0
 \quad\text{in probability as }N\to\infty.
\end{equation*}

We first show that, on $G_{N}$, 
\begin{equation*}
 \|\rho Y_N-\widetilde H_N\|_{K_{T,R}}
 \le2\omega(H_N;\delta_N,K_{T,L}),
\end{equation*}
where for each $a>0$  
\begin{equation*}
 \omega(H_{N};a,K_{T,L}):=
       \sup_{\substack{z,w\in K_{T,L}\\\|z-w\|_\infty\le a}}|H_{N}(z)-H_{N}(w)|.
\end{equation*}
For every $\tau\ge0$ and $k\in\Z$, evaluating $r_\tau(x)=\rho x+h_\tau(x)$
at $x=X_k(\tau)$ gives $h_\tau(X_k(\tau))=k-\rho X_k(\tau)$,
since $r_\tau(X_k(\tau))=k$.
Applying this identity at $\tau=0$ and $\tau=tN^2$ gives, for every
$t\ge0$ and $k\in\Z$,
\begin{equation*}
 \rho Y_N\!\left(t,\dfrac{k}{\rho N}\right)
 =H_N\!\left(0,\dfrac{X_k(0)}{N}\right)
       -H_N\!\left(t,\dfrac{X_k(tN^2)}{N}\right).
\end{equation*}
Fix $(t,u)\in K_{T,R}$ and let $k\in\{\lfloor\rho Nu\rfloor, \lfloor\rho Nu\rfloor+1\}$.
On $G_N$, Lemma~\ref{lem:ips-tagged-localization} shows that
\begin{equation*}
 \left|\frac{X_k(0)}{N}\right|,\ \left|\frac{X_k(tN^2)}{N}\right| \le L \quad \text{and} \quad
 \max_{s\in\{0,t\}}\left|\frac{X_k(sN^2)}{N}-u\right|\le\delta_N.
\end{equation*}
Together with \eqref{eq:ips-height-difference-fields}, this yields
\begin{equation*}
 \left|\rho Y_N\!\left(t,\dfrac{k}{\rho N}\right)-\widetilde{H}_N(t,u)\right|
 \le2\omega(H_N;\delta_N,K_{T,L}).
\end{equation*}
Since $Y_N$ is extended by linear interpolation,
the same bound holds with $Y_N(t,u)$ in place of $Y_N(t,k/(\rho N))$.
Taking the supremum over $(t,u)\in K_{T,R}$ proves the claimed estimate.

We next claim that $\omega(H_N;\delta_N,K_{T,L})$
converges to zero in probability as $N\to\infty$.
Fix $\varepsilon>0$. For any fixed $a>0$, note that
\begin{align*}
 \P[^\circ]{2\omega(H_N;\delta_N,K_{T,L})>\varepsilon}
 \le \P[^\circ]{\delta_N>a} +\P[^\circ]{\omega(H_N;a,K_{T,L})>\varepsilon/2}.
\end{align*}
Since $\delta_N$ converges to zero in probability,
letting $N\to\infty$ gives
\begin{equation*}
 \limsup_{N\to\infty}
 \P[^\circ]{2\omega(H_N;\delta_N,K_{T,L})>\varepsilon}
 \le
 \limsup_{N\to\infty}
 \P[^\circ]{\omega(H_N;a,K_{T,L})>\varepsilon/2}.
\end{equation*}
Lemma~\ref{lem:ssep-Palm-height-coupling} and the joint continuity
of $\ms H$ in space and time yield
\begin{equation*}
 \lim_{a\downarrow0}\limsup_{N\to\infty}
 \P[^\circ]{\omega(H_N;a,K_{T,L})>\varepsilon/2}=0,
\end{equation*}
which proves the claim.

Combining the above estimates, we obtain as $N\to\infty$
\begin{align*}
 \P[^\circ]{\|\rho Y_N-\widetilde{H}_N\|_{K_{T,R}}>\varepsilon}
 &\le \P[^\circ]{G_N^c}
 +\P[^\circ]{2\omega(H_N;\delta_N,K_{T,L})>\varepsilon}
 \longrightarrow0,
\end{align*}
which completes the proof.
\end{proof}

We are in a position to prove Theorem~\ref{thm:ssep-all-tagged}.

\begin{proof}[Proof of Theorem~\ref{thm:ssep-all-tagged}]
Lemmas~\ref{lem:ssep-Palm-height-coupling} and
\ref{lem:ips-tagged-height-comparison} imply that, under $\bb P^\circ$,
the sequence of $D([0,\infty),C(\R))$-valued random variables $\{Y_N\}_{N\in\N}$
converges weakly to $\rho^{-1}\widetilde{\ms H}$ as $N\to\infty$.
This limit is a continuous centered Gaussian field.
It remains to show that $\rho^{-1}\widetilde{\ms H}$ has the covariance \eqref{eq:ssep-main-tagged-covariance} of $\ms Y$.

Let $u,v\in\R$ and write $d:=u-v$.
From the definition of the semigroup $P_{t}$
and the identity $\Delta|\cdot|=2\delta_0$ (in the distributional sense),
\begin{align*}
(P_t|\cdot|)(d)-|d|
=\int_0^t \frac{d}{ds}(P_s|\cdot|)(d)\,ds 
=\frac12\int_0^t (P_s \Delta |\cdot|)(d)\,ds 
=\int_0^t p_s(d)\,ds
=A_t(d).
\end{align*}
Using this identity together with \eqref{eq:ssep-main-B-covariance}
and the semigroup property of $P_t$, we obtain
\begin{equation*}
 \E{\{B(u)-(P_tB)(u)\}\{B(v)-(P_sB)(v)\}}
 =\dfrac{\chi}{2}\{A_t(d)+A_s(d)-A_{t+s}(d)\}.
\end{equation*}
Furthermore,
\begin{equation*}
 \begin{aligned}
 &\E{
   \left\{\sqrt\chi\int_0^t\int_{\R}p_{t-r}(u-w)\,W(dr\,dw)\right\}
   \left\{\sqrt\chi\int_0^s\int_{\R}p_{s-r}(v-w)\,W(dr\,dw)\right\}}
       \\
 &\quad=\chi\int_0^{t\wedge s}\int_{\R}
       p_{t-r}(u-w)p_{s-r}(v-w)\,dw\,dr\\
 &\quad=\chi\int_0^{t\wedge s}p_{t+s-2r}(d)\,dr
 =\dfrac{\chi}{2}\{A_{t+s}(d)-A_{|t-s|}(d)\}.
 \end{aligned}
\end{equation*}
Combining these computations with the independence of $B$ and $W$,
we see that $\rho^{-1}\widetilde{\ms H}$ has covariance \eqref{eq:ssep-main-tagged-covariance}.
Both $\rho^{-1}\widetilde{\ms H}$ and $\ms Y$ are continuous centered Gaussian fields, so they have the same law,
and Theorem~\ref{thm:ssep-all-tagged} follows.
\end{proof}

\section*{Acknowledgment}
K. Tsunoda has been supported by JSPS KAKENHI Grant Number JP26K06832.

\section*{Use of generative AI}
Generative AI tools were used to generate proofs and prepare the manuscript.

\enlargethispage{2\baselineskip}

\end{document}